\documentclass{article}

\usepackage{amsmath}
\usepackage{amssymb}
\usepackage{mathtools}
\usepackage{bbm} 
\usepackage[mathscr]{eucal}
\usepackage{mathrsfs}
\usepackage{stmaryrd}
\usepackage{centernot}

\usepackage[utf8]{inputenc}
\usepackage[T1]{fontenc}
\usepackage{csquotes}
\usepackage{microtype}

\usepackage{hyperref}

\newcommand{\N}{\mathbb N}

\newcommand{\Q}{\mathbb Q}

\let\strokeL\L
\DeclareUnicodeCharacter{0141}{\strokeL}
\renewcommand{\L}{\mathbb L}

\newcommand{\bSigma}{\mbf\Sigma}

\newcommand{\msf}{\mathsf}

\newcommand{\mbf}{\mathbf}

\renewcommand{\phi}{\varphi}
\renewcommand{\theta}{\vartheta}

\newcommand{\xto}{\xrightarrow}

\newcommand{\theo}[1]{\mathsf{#1}}

\usepackage{mleftright} 

\newcommand{\set}[1]{\mleft\{#1\mright\}}
\newcommand{\setb}[2]{\set{#1\,\middle|\,#2}}

\newcommand{\lointer}[1]{\mleft(#1\mright]}

\ExplSyntaxOn
\clist_new:N \l__sem_props_clist
\bool_new:N  \l__sem_bool
\NewDocumentCommand \SemArg { m m m }
{
  \clist_set:Nn \l__sem_props_clist {#2}
  \bool_set_false:N \l__sem_bool
  \clist_map_inline:nn {#1}
  { \clist_if_in:NnT \l__sem_props_clist {##1}
    { \bool_set_true:N \l__sem_bool \clist_map_break: } }
  \bool_if:NTF \l__sem_bool { \mleft( #3 \mright) } { #3 }
}
\ExplSyntaxOff

\DeclareMathOperator{\cf}{cf}

\NewDocumentCommand{\compl}{O{} m}{\complement\SemArg{l}{#1}{#2}}

\NewDocumentCommand{\fseq}{O{} m}{\SemArg{p,l,o}{#1}{#2}^{<\omega}}
\NewDocumentCommand{\bim}{O{} m O{} m}{\SemArg{b,l,o}{#1}{#2}_!\SemArg{l}{#3}{#4}}

\usepackage[thmmarks, amsmath]{ntheorem} 

\usepackage{enumitem}
\newlist{parts}{enumerate}{1}
\setlist[parts]{label=(\alph*),ref=\thetheoremcounter~(\alph*)}
\newlist{tfae}{enumerate}{1}
\setlist[tfae]{label=(\roman*)}

\usepackage[compress]{cleveref-forward}
\crefname{tfae}{condition}{conditions}
\Crefname{tfae}{Condition}{Conditions}
\newcommand{\createtheoremtype}[3]{%
  \newtheorem{#1}[theoremcounter]{\MakeUppercase #2}%
  \crefname{#1}{#2}{#3}%
  \Crefname{#1}{\MakeUppercase #2}{\MakeUppercase #3}%
  \AddToHook{env/#1/begin}{\crefalias{theoremcounter}{#1}}
  \AddToHook{env/#1/begin}{\crefalias{partsi}{#1}}
}

\makeatletter
\renewtheoremstyle{plain}%
{\item[\hskip\labelsep \theorem@headerfont ##1\ ##2\theorem@separator]}
{\item[\hskip\labelsep \theorem@headerfont ##1\ ##2\ {\normalfont(##3)}\theorem@separator]}
\renewtheoremstyle{nonumberplain}%
{\item[\hskip\labelsep \theorem@headerfont ##1\theorem@separator]}%
{\item[\hskip\labelsep \theorem@headerfont ##1\ {\normalfont(##3)}\theorem@separator]}%
\makeatother

\theoremseparator{.}
\createtheoremtype{lemma}{lemma}{lemmas}
\createtheoremtype{proposition}{proposition}{propositions}
\createtheoremtype{theorem}{theorem}{theorems}
\createtheoremtype{corollary}{corollary}{corollaries}
\createtheoremtype{conjecture}{conjecture}{conjectures}
\theorembodyfont{\normalfont}
\createtheoremtype{definition}{definition}{definitions}
\theoremheaderfont{\normalfont\itshape}
\createtheoremtype{fact}{fact}{facts}
\createtheoremtype{remark}{remark}{remarks}
\createtheoremtype{example}{example}{examples}
\createtheoremtype{question}{question}{questions}

\theorempreskip{0pt}
\theorempostskip{0pt}
\theoremheaderfont{\normalfont\bfseries}
\theorembodyfont{\itshape}

\crefname{sublemma}{lemma}{lemmas}
\Crefname{sublemma}{Lemma}{Lemmas}

\theorempreskip{\topsep}
\theorempostskip{\topsep}
\theoremheaderfont{\normalfont\itshape}
\theorembodyfont{\normalfont}
\theoremsymbol{\ensuremath{\square}}
\makeatletter
\newtheoremstyle{namedproof}%
  {\item[\hskip\labelsep
    \theorem@headerfont ##1\theorem@separator]}%
  {\item[\hskip\labelsep
    \theorem@headerfont ##3\theorem@separator]}%
\makeatother
\theoremstyle{namedproof}
\newtheorem{proof}{Proof}

\theorempreskip{0pt}
\theorempostskip{0pt}
\theoremsymbol{\ensuremath{\blacksquare}}
\theoremheaderfont{\normalfont\bfseries}
\theoremsymbol{}
\theoremstyle{plain}

\usepackage{tikz-cd}
\tikzset{
  symbol/.style={
    draw=none,
    every to/.append style={
      edge node={node [sloped, transform shape, auto=false]{\scalebox{2}[1]{$#1$}}}}
  }
}
\usepackage{stackengine,xcolor}
\stackMath

\usepackage[style=alphabetic,maxnames=99,maxbibnames=99,maxcitenames=99,isbn=false,doi=false,url=true]{biblatex}
\usepackage[margin=1in]{geometry}

\DeclareMathOperator*{\colim}{colim}
\DeclareMathOperator{\rk}{rk}

\begin{document}
\title{Sharps in second-order arithmetic}
\author{Sven Manthe}
\date{}
\maketitle
\begin{abstract}
  Most equivalent formulations of $0^\#$ persist in second-order arithmetic. In particular, an additional fixed point argument enables Kunen's theorem. While Woodin's conjecture regarding the equivalence with $\Sigma^1_1$-determinacy remains open, we compare the $\theo{ZFC}$-proofs and strengthen previous work on Harrington's principle: the determinacy of a usually employed game does not yield $0^\#$ in second-order arithmetic.
\end{abstract}

\section{Introduction}
There are many equivalent ways to describe $0^\#$, the starting point of inner model theory: The least nontrivial mouse, indiscernibles for the constructible universe, a nontrivial elementary embedding $L\to L$. A classical result relating determinacy with large cardinals is the Martin-Harrington theorem \cite{harringtondetsharp}: $\Sigma^1_1$-determinacy is equivalent to the existence of $0^\#$. All these objects can be investigated in more effective settings, like second-order arithmetic, but not all classical proofs are effective.\par
Obtaining sharps from determinacy is ineffective: Harrington's proof and its variants \cite{mansfieldweitkampdst,samiforcingfree} proceed by extracting many $L$-cardinals from a winning strategy for a game, obtaining Harrington's principle of \cite{schindlerhpso}, which violates covering. Not even third-order arithmetic suffices for the proof from Harrington's principle, although the existence of $\omega_2$ suffices by an elementary argument. \cite[Theorems 3.1 and 3.2]{schindlerhpso} construct models of second- and third-order arithmetic in which Harrington's principle holds, but $0^\#$ does not exist. Woodin conjectures that the equivalence is nonetheless provable in second-order arithmetic \cite[12]{schindlerhpso}.\par
We now describe this article.\par
In \cref{secsharps} we prove some of the classical equivalences in second-order arithmetic.\par
Besides determinacy, Kunen's theorem that the existence of a nontrivial elementary embedding $L\to L$ suffices is usually proven ineffectively. Namely, the iterability proof for the derived ultrafilter (or analogous proofs to obtain indiscernibles directly) requires fixed points of ultrapower embeddings. In $\theo{ZFC}$, sufficiently large regular cardinals are fixed points. In second-order arithmetic, we provide a different argument.\par
We also observe that the classical proof of the equivalence of $<\omega^2-\Sigma^1_1$-determinacy and $0^\#$ works in second-order arithmetic. Thus, Woodin's conjecture is equivalent to the question whether $\Sigma^1_1$-determinacy implies $<\omega^2-\Sigma^1_1$-determinacy in second-order arithmetic. This is related to the open question of obtaining a direct proof of this implication in $\theo{ZFC}$, which does not factor through $0^\#$.\par
In \cref{secproofs} we compare the classical proofs of sharps from determinacy. They define three different games, and the strengths of their determinacy are comparable (in fact, the payoff sets are $\subseteq$-comparable). Moreover, all proofs only use determinacy of the weakest game $\msf F$ stated in \cite{mansfieldweitkampdst}. By a genericity argument, the determinacy of $\msf F$ is equivalent to a quantitative strengthening of Harrington's principle.\par
Finally, in \cref{secmodel} we adapt the construction of \cite{schindlerhpso} to build a model in which $\msf F$ is determined, but $0^\#$ does not exist.
\section*{Acknowledgements}
I would like to thank the Münster set theory group, in particular Ralf Schindler and Shervin Sorouri, for helpful discussion. I also thank Jan Kruschewski for pointers to the literature. Funded by the Deutsche Forschungsgemeinschaft (DFG, German Research Foundation) under Germany's Excellence Strategy EXC 2044/2 –390685587, Mathematics Münster: Dynamics–Geometry–Structure.
\section*{AI use}
Claude Fable/Opus 5 and ChatGPT Astra 6/6.2 where used to discuss arguments and proofread the manuscript, but did not generate the main arguments.
\section{Conventions}
\subsection{Higher-order arithmetic}
We throughout work in $\theo{ZFC}^-$, Zermelo-Fraenkel set theory without the power set axiom, thus with collection instead of replacement, and with the well-ordering principle instead of choice. This theory is mutually interpretable with second-order arithmetic \cite[Corollary 5.3]{z2compzfc} and these interpretations preserve the objects under consideration. (The latter property fails for $\theo{Z}^-$ despite equiconsistency \cite[Theorem 1.1]{z2compzfc}, and collection seems necessary for our arguments. $\theo{ZF}^-$ however suffices for our main results, since their statements are absolute for some $L[x]$.)\par
We usually write $Z_2$ for $\theo{ZFC}^-+V=H_{\omega_1}$. More generally, $Z_{n+2}$ denotes $\theo{ZFC}^-+V=H_{\beth_n^+}$.
\subsection{Elementarity and amenability}
In $\theo{ZFC}^-$, since $L_{\omega_1}$ may be a proper class, in general we cannot take fully elementary substructures. Thus, we often use $\Sigma_1$-elementarity instead, relying on the following fact.
\begin{fact}
  If $M\models\theo{ZFC}^-$ and $j\colon M\to_{\Delta_0}N$ is cofinal, then $j$ is fully elementary.
\end{fact}
Analogously, an unbounded $\Delta_0$-indiscernible sequence is fully indiscernible.\par
The ultrafilter $U$ derived from an elementary embedding $L\to L$ with critical point $\kappa$ is weakly amenable, that is, the structure $(L_{\kappa^{+L}},U)$ is amenable.\par
In $\theo{ZFC}^-$, since $V_\alpha$ may be a proper class, we cannot use Scott's trick to show that ultrapowers are set-like. We regard being set-like as part of being well-founded and thus do not mention it explicitly; ultrafilters that are derived from embeddings are also set-like.
\subsection{Miscellaneous}
We suppose $0\in\N$ and call elements of $\N^\N$ reals. We denote the difference hierarchy of a pointclass $\Gamma$ \cite[Section 22.E]{kechrisdst} by $\alpha-\Gamma$ and $<\alpha-\Gamma$. For a real $x$, the relative Church-Kleene ordinal is denoted by $\omega_1^x$. Of course, all results relativize, but we usually only state the absolute version. An ordinal $\alpha$ is $x$-admissible if $L_\alpha[x]$ models Kripke-Platek set theory, possibly without the axiom of infinity.
\section{Known characterizations of $0^\#$}\label{secsharps}
In $\theo{ZFC}$, there are many equivalent formulations of the existence of $0^\#$, most of which persist in $\theo{ZFC}^-$. We obtain:
\begin{theorem}
  The following are equivalent:
  \begin{tfae}
  \item There is an iterable premouse of the form $(L_\alpha,{\in},U)$.
  \item There is a nontrivial elementary embedding $(L,{\in})\to(L,{\in})$.
  \item There is a proper class sequence of order indiscernibles for $(L,{\in})$.
  \item All $<\omega^2-\Sigma^1_1$-games are determined.
  \end{tfae}
\end{theorem}
In $\theo{ZFC}$, they are also equivalent to $\Sigma^1_1$-determinacy, but in $\theo{ZFC}^-$, this question remains open. Jensen's covering lemma would provide another clause in $\theo{ZFC}$, which cannot be reasonably formulated in $\theo{ZFC}^-$. We first discuss the equivalence of (i) to (iii) and then the equivalence with (iv).\par
Much remaining theory of $0^\#$ can be generalized to second-order arithmetic, too. For instance, assuming $0^\#$, every elementary embedding $L\to L$ is induced by a strictly increasing map of the indiscernibles to themselves; while usual proofs \cite[Corollary 10.44]{schindlerbook} superficially use cardinals, it suffices to use fixed points of the indiscernibles instead.
\subsection{Iterability}
The usual proofs of (i)$\implies$(iii)$\implies$(ii) do not require the power set axiom. The classical proofs of (ii)$\implies$(i) (Kunen's original proof seems to be unpublished, but is treated in textbooks \cite[Theorem 21.1]{kanamoribook},\cite[Theorem 10.39]{schindlerbook}; (ii)$\implies$(iii) is proved directly in \cite[Theorem 18.20]{jechbook}), however, employ a proper class of cardinals to obtain fixed points. The following result is a slight strengthening of (ii)$\implies$(i).
\begin{proposition}\label{literab}
  Let $U$ be a normal $L$-ultrafilter with well-founded ultrapower. Then $(L,{\in},U)$ is iterable.
\end{proposition}
To deduce (ii)$\implies$(i), apply \cref{literab} to the derived ultrafilter and pass to an initial segment $L_\alpha$ according to the preferred indexing scheme.\par
We show $\alpha$-iterability by induction on $\alpha$, building upon a proof of Dodd \cite[Section 12]{doddbook} that uses the proper class of cardinals only in the limit case. Let $M_\alpha$ be the $\alpha$-th iterate of $(L,U)$ and $j_{\alpha\beta}\colon M_\alpha\to M_\beta$ be the iteration maps. If $M_\alpha$ is well-founded, we may assume that $M_\alpha$ is transitive and write $M_\alpha=(L,U_\alpha)$. Let $\kappa_\alpha$ be the critical point of $j_{\alpha,\alpha+1}$.\par
We first give a modern presentation of Dodd's proof for the successor case. Suppose that $M_\alpha$ is well-founded and $\alpha>0$. We show that $M_{\alpha+1}$ is well-founded by providing an embedding (in fact, an isomorphism of underlying sets)
\[\sigma\colon M_{\alpha+1}\to M_\alpha=L,j_{0,\alpha+1}(f)(\kappa_{i_1},\dots,\kappa_{i_n},\kappa_\alpha)\mapsto j_{0\alpha}j_{01}(f)(\kappa_{i_1},\dots,\kappa_{i_n},\kappa_\alpha).\]
\vspace{-\baselineskip} 
\begin{remark}
  If $j_{01}$ were definable in $L$, we could argue $j_{0\alpha}(j_{01}(f))=j_{0\alpha}(j_{01})(j_{0\alpha}(f))=j_{\alpha,\alpha+1}(j_{0\alpha}(f))=j_{0,\alpha+1}(f)$. Using weak amenability, we may indeed set $j_{0\alpha}(j_{01})=\bigcup_{L\ni X\subseteq j_{01}}j_{0\alpha}(X)$, but identifying this with $j_{\alpha,\alpha+1}$ requires $M_{\alpha+1}$ to be well-founded.
\end{remark}
We show that $\sigma$ is well-defined and $\Delta_0$-elementary.\par
Suppose that $M_{\alpha+1}\models\phi(j_{0,\alpha+1}f(\kappa_i,\kappa_\alpha))$. By weak amenability, $X=\setb{\lambda}{\setb{\beta}{M_\alpha\models\phi(f(\lambda,\beta))}\in U}$ is a well-defined element of $L$. By Łos's theorem, $\setb{\beta}{M_\alpha\models\phi(j_{0\alpha}f(\kappa_i,\beta))}\in U_\alpha$, that is, $\kappa_i\in j_{0\alpha}(X)$. By normality, $X=\setb{\lambda}{L\models\phi(j_{01}f(\lambda,\kappa_0))}$. Thus $\kappa_i\in j_{0\alpha}\setb{\lambda}{L\models\phi(j_{01}f(\lambda,\kappa_0))}$, that is, $L\models\phi(j_{0\alpha}j_{01}f(\kappa_i,\kappa_\alpha))$.\par
The converse follows by negating $\phi$, and well-definedness for $\phi(x,y)$ being $x=y$. This finishes the successor case.\par
For $\lambda$ limit, suppose that $M_\lambda$ is well-founded for $\alpha<\lambda$. Let $X\subseteq L$ be the class of common fixed points of all $j_{0\alpha}$. We first repeat Dodd's proof that $M_\lambda$ is well-founded if $X$ is unbounded in the ordinals.\par
In any case, $X$ is a $\Delta_0$-elementary substructure of $L$. For $\alpha\le\lambda$ let $X_\alpha$ be the least $\Delta_0$-elementary substructure with $X\cup\setb{\kappa_i}{i<\alpha}\subseteq X_\alpha$. Explicitly, $X_\alpha=\setb{f(\kappa_{i_1},\dots,\kappa_{i_n})}{f\in X,i<\alpha}$. Let $M'_\alpha$ be the transitive collapse of $X_\alpha$ and $j'_{\alpha\beta}\colon M'_\alpha\to_{\Delta_0}M'_\beta$ be induced by the inclusion $X_\alpha\to X_\beta$.
\begin{lemma}\cite[Lemma 12.19]{doddbook}\label{compare}
  $M'_\alpha=M_\alpha$ and $j'_{\alpha\beta}=j_{\alpha\beta}$ for $\alpha\le\beta<\lambda$.
\end{lemma}
\begin{proof}
  We proceed by induction on $\beta$. The limit case follows from the universal property of the colimit as $X_\beta=\bigcup_{\alpha<\beta}X_\alpha\cong\colim_{\alpha<\beta}X_\alpha$.\par
  For the successor case, write $\sigma_\alpha\colon X_\alpha\cong M'_\alpha$.\par
  We first show $\kappa_\alpha\subseteq X_\alpha$. For $\xi<\kappa_\alpha$, write $\xi=j_{0\alpha}f(\kappa_{i_1},\dots,\kappa_{i_n})$ with $f\colon\kappa^n\to\kappa$. Then $f=(\sigma_0^{-1}f)|_\kappa$ and $\sigma_0^{-1}f\in X$ yield
  \[\xi=j_{0\alpha}\sigma_0^{-1}f(\kappa_{i_1},\dots,\kappa_{i_n})=\sigma_0^{-1}f(\kappa_{i_1},\dots,\kappa_{i_n})\in X_\alpha.\]\par
  In particular, $\sigma_{\alpha+1}(\kappa_\alpha)=\kappa_\alpha$. It suffices to show that $U_\alpha$ is the ultrafilter derived from $j'_{\alpha,\alpha+1}$. Indeed, since $X_{\alpha+1}=\setb{f(\kappa_\alpha)}{f\in X_\alpha}$, also $M'_{\alpha+1}=\setb{j'_{\alpha,\alpha+1}f(\kappa_\alpha)}{f\in M_\alpha}$, that is, $M'_{\alpha+1}$ is an ultrapower of $M'_\alpha$.\par
  Suppose $a\in U_\alpha$, that is $\kappa_\alpha\in j_{\alpha,\alpha+1}a$. Since $j_{\alpha,\alpha+1}a=j_{\alpha,\alpha+1}(\sigma_\alpha^{-1}(a)\cap\kappa_\alpha)=\sigma_\alpha^{-1}(a)\cap\kappa_{\alpha+1}$, we deduce $\kappa_\alpha\in\sigma_\alpha^{-1}a$. Thus $\kappa_\alpha=\sigma_{\alpha+1}\kappa_\alpha\in \sigma_{\alpha+1}\sigma_\alpha^{-1}a=j'_{\alpha,\alpha+1}a$.
\end{proof}
Then $M_\lambda$ is well-founded since the isomorphisms $X_\beta\cong M_\beta$ induce an isomorphism $X_\lambda\cong\colim X_\beta\cong\colim M_\beta\cong M_\lambda$:
\[\begin{tikzcd}
    X_0\ar[symbol=\subseteq]{r}\ar[symbol=\cong]{d}&X_1\ar[symbol=\subseteq]{r}\ar[symbol=\cong]{d}&\dots\ar[symbol=\subseteq]{r}&X_\lambda\ar[symbol=\cong]{d}\\
    M_0\ar{r}{j_{01}}&M_1\ar{r}{j_{12}}&\dots\ar{r}{j_{\alpha\lambda}}&M_\lambda.
\end{tikzcd}\]\par
It remains to show that the class $X$ of fixed points is unbounded. In $\theo{ZFC}$ this is easy as cardinals of sufficiently high $L$-cofinality are fixed points. In $\theo{ZFC}^-$, however, the cardinals may be bounded, and we provide a different argument.\par
An ordinal $\xi$ is a fixed point of an iteration map $j_{\alpha\beta}$ if and only if $j_{\alpha\beta}''\xi\subseteq\xi$ and $\cf^L\xi\ne\kappa_\alpha$, since the latter condition is equivalent to continuity. The usual proof that $\setb{\xi}{f''\xi\subseteq\xi}$ is closed unbounded for any function $f$ does not require the power set axiom. Thus $C=\bigcap_{\alpha,\beta<\lambda}\setb{\xi}{j_{\alpha\beta}''\xi\subseteq\xi}$ is unbounded. Thus $\setb{\xi\in C}{\cf^L\xi\ne\kappa_\alpha}$ is unbounded for all but possibly one $\alpha<\lambda$. If it is unbounded for $\alpha=0$, we are done. Otherwise, we consider the tail
\[M_1\xto{j_{1,2}}M_2\to\dots\]
of the given iteration. For this iteration, $X\supseteq\setb{\xi\in C}{\cf^L\xi\ne\kappa_1}$ is unbounded. By Dodd's argument above, its colimit is well-founded. Finally, this colimit is isomorphic to $M_\lambda$.
\begin{remark}
  We do not show directly that $X$ is unbounded. A posteriori, this follows as sufficiently large Silver indiscernibles are fixed points. In other words, the treated case that some $\setb{\xi\in C}{\cf^L\xi\ne\kappa_\alpha}$ is bounded is impossible.
\end{remark}
\subsection{Determinacy}
We now discuss the routine adaptation of the classical proof of the equivalence of $0^\#$ and $<\omega^2-\Sigma^1_1$-determinacy to $\theo{ZFC}^-$. Both implications are discussed in \cite[§0]{duboseitersharp}, necessity of determinacy is also discussed in \cite[Theorem 5.3.9]{martindetbook}, and both directions are implicit in the proof of \cite[Theorem 3.7]{countablethis}. Applicability in third-order arithmetic is considered in \cite[Appendix B]{chenghpbook}.\par
The proof of necessity requires no relevant changes, and we only briefly sketch the main idea for the reader's convenience. The proof generalizes the classical proof of $\Sigma^1_1$-determinacy. It suffices to handle the $\omega\cdot n-\bSigma^1_1$-complete set of sequences of $\omega\cdot n$ total orders on $\N$ with a maximal element such that the least index which carries no well-order is even. We unravel this game to an open game where the players simultaneously produce embeddings of their orders into the ordinals. A constructible winning strategy in the unraveled game can be integrated along a countably complete $L$-ultrafilter to a winning strategy in the original game. Roughly, a factor of $\omega$ can be gained by requiring the more significant components to choose their maximum first, and another factor of $n$ by employing $L$-ultrafilters on $n$ different cardinals.\par
The proof of sufficiency needs minor changes, restricting to $\Sigma_1$-elementary substructures to circumvent undefinability of truth if $\omega_1$ does not exist.\par
We employ the following games $G_\phi$, for $\phi$ a formula in $n$ variables: Let $o\colon\N\to\omega\cdot(n+1)$ be computable with fibers containing infinitely many even and odd numbers. The moves of a player $p$ in $o^{-1}(\alpha)$ are used to code a total order $\gamma_\alpha^p$. If some player does not play a well-order, the player who does so at the least index loses. Otherwise, set $\rho_i=\sup_{p,m}\gamma_{\omega\cdot i+m}^p$. Then player I wins if and only if $L_{\rho_n}\models\phi(\rho_0,\dots,\rho_{n-1})$.
\begin{lemma}
  If $S$ is a winning strategy of player I in $G_\phi$, then there is a closed unbounded class $C$ of countable ordinals such that for $\rho_0<\dots<\rho_n$ in $C$ there is a play $x$ consistent with $S$ that gives these $\rho_i$.
\end{lemma}
\begin{proof}
  Let $\xi$ be a countable ordinal. For $\beta<\omega\cdot(n+1)$, let $B_\beta$ be the set of plays $x$ compatible with $S$ such that $\gamma_\alpha^{\text{II}}<\xi$ for $\alpha\le\beta$. Let $f(\xi)$ be the supremum of $\gamma_\beta^{\text{I}}$ in $x$ over $x\in B_\beta$ and $\beta$. Since $B_\beta$ is analytic, $f(\xi)$ is countable. Set $C=\setb{\xi}{f''\xi\subseteq\xi}$.\par
  Given $\rho_i\in C$, choose $x$ such that $\gamma_{\omega\cdot i+n}^{\text{II}}\to\rho_i$.
\end{proof}
An analogous result holds for player II.\par
Let $C$ be the closed unbounded class given by intersecting these classes for all $\Sigma_1$-formulas $\phi$ and the closed unbounded class of $\rho$ such that $L_\rho$ is a $\Sigma_1$-elementary substructure of $L_{\omega_1}$ (which may equal $L$). Then $C$ is a class of $\Sigma_1$-indiscernibles for $L_{\omega_1}$ and we obtain $0^\#$.
\begin{remark}
  The proof also shows \cite[Theorem 3.7]{countablethis}: A real $x$ satisfies $x\ge_T0^\#$ if and only if $x$ uniformly computes winning strategies for all $<\omega^2-\Sigma^1_1$-games. It is not clear to the author whether in $\theo{ZFC}$ every winning strategy for the universal $\Sigma^1_1$-game computes $0^\#$.
\end{remark}
\begin{remark}
  Between the proof of $0^\#$ from $<\omega^2-\Sigma^1_1$-determinacy and $\Sigma^1_1$-determinacy, Martin obtained it using $3-\Sigma^1_1$-determinacy, as remarked after \cite[Theorem 5.3.10]{martindetbook}. We thank Martin for informing us that this proof is lost. \cite[Section 1.4]{samiforcingfree} suggests that his proof also used Harrington's principle and thus requires the power set axiom.
\end{remark}
\section{Harrington's principle and the known proofs}\label{secproofs}
We compare proofs in the literature \cite{harringtondetsharp,mansfieldweitkampdst,samiforcingfree}. While they use different definitions of payoff sets to apply determinacy, they follow the same proof strategy. After obtaining a winning strategy for their payoff, they derive a property about coding $L$-power sets into a single real, which is most directly expressed by the weakest payoff set \cite[Definition 7.15]{mansfieldweitkampdst}. This property can then be made independent of a parameter, either by forcing with tagged trees \cite{harringtondetsharp} or collapse forcing \cite[Lemma 7.18]{mansfieldweitkampdst} or a direct Baire category argument \cite{samiforcingfree}. This independent version is a quantitative strengthening of Harrington's principle, which yields $0^\#$ in $\theo{ZFC}$, but not in $\theo{ZFC}^-$.
\subsection{Harrington's principle}
All known proofs of $0^\#$ from $\Sigma^1_1$-determinacy factor through the following principle:
\begin{definition}
  Harrington's principle states that there is a real $x$ such that all $x$-admissible ordinals are cardinals in $L$.
\end{definition}
For instance, all $0^\#$-admissible ordinals but $\omega$ are Silver indiscernibles, thus cardinals in $L$. Conversely, $\theo{ZFC}$ proves that Harrington's principle implies $0^\#$. While this is an immediate corollary of the covering lemma, there is also a more direct proof in fourth-order arithmetic (or even $\theo{ZFC}^-$ and $\omega_2$ exists) \cite[§1]{harringtondetsharp}\cite[Theorem 3.6]{schindlerhpso}. This implies the following folklore result, which yields a boldface version of Woodin's conjecture by \cref{hpofdet}:
\begin{proposition}
  If the boldface version of Harrington's principle holds, then $x^\#$ exists for all reals $x$.
\end{proposition}
\begin{proof}
  For a real $x$, let $y\ge_Tx$ witness Harrington's principle relative to $x$. By Harrington's principle relative to $y$, $L[y]\models\theo{ZFC}$. Thus $x^\#$ exists in $L[y]$, hence in $V$.
\end{proof}
By a condensation argument, it suffices to verify Harrington's principle for countable $x$-admissible ordinals. Thus, similar to $\Sigma^1_1$-determinacy or the existence of $0^\#$, Harrington's principle is a projective, in fact $\Sigma^1_3$, statement. In particular, the models of \cite{schindlerhpso} share their $H_{\omega_1}$ with no model of $\theo{ZFC}$, motivating that their forcings collapse all cardinals instead of cutting them off.\par
We now discuss two strengthenings of Harrington's principle, by strengthening the cardinality conclusion or weakening the admissibility hypothesis.\par
Instead of merely demanding that $x$-admissible ordinals are cardinals in $L$, one could demand that they satisfy some large cardinal property as befits Silver indiscernibles. While they are limit cardinals in the model of \cite[Theorem 3.1]{schindlerhpso}, even demanding regularity carries more large cardinal strength. Although such strengthenings do not seem to be easily deducible from determinacy, they also do not suffice to obtain $0^\#$ in second- or third-order arithmetic \cite[Theorems 4.2 and 4.9]{schindlerhpso}.\par
For weakening the hypothesis, we first rephrase Harrington's principle using ``acceptability'', a local version of the generalized continuum hypothesis. Namely, an $x$-admissible ordinal $\alpha$ is a cardinal in $L$ if and only if all $\beta<\alpha$ satisfy $P(\beta)\cap L\subseteq L_\alpha[x]$. Thus, demanding $P(\beta)\cap L\subseteq L_{\beta+1}[x]$ for all $\beta$ is a ``quantitative'' strengthening of Harrington's principle.
\subsection{Payoff sets}
While there are slight variations between payoff sets in the literature, there are three significantly different variants.\par
Harrington's payoff set $\msf H$ is defined as follows. The moves of player I code a total order, and the moves of player II code an $\in$-structure. Player II wins if either player I plays no well-order or player I plays a well-order $\beta$ and player II plays an end extension of $L_\beta$.\par
Mansfield and Weitkamp use a payoff set due to Friedman
\[\msf F=\setb x{\forall\kappa<\omega_1^x(P(\kappa)\cap L_{\omega_1^x}\subseteq L_{\kappa+1}[x])}.\]\par
One could replace $\kappa+1$ by $\kappa+\alpha$ for any nonzero computable ordinal $\alpha$ without affecting later arguments. For instance, the original argument uses $\alpha=3$ to simplify the definability analysis.\par
Sami's payoff is suggested by Gandy's basis theorem:
\[\msf S=\setb b{\exists a(\omega_1^a=\omega_1^b\land\forall x\le_ha(x\le_T b))}.\]\par
Observe that $\msf S$ is Turing invariant and $\msf F$ arithmetically invariant. We will investigate the original, Turing invariant version $\msf H_T$ of Harrington's payoff set, given by the $x$ satisfying the following conditions:
\begin{proposition}\cite[Definition 3.1]{harringtondetsharp}
  For a real $x$, the following are equivalent:
  \begin{tfae}
  \item For all $\alpha<\omega_1^x$, $x$ computes a code for $L_\alpha$.
  \item For all $\alpha<\omega_1^x$, $x$ computes a code for an end extension of $L_\alpha$.
  \item $x$ computes a code for an end extension of $L_{\omega_1^x}$.
  \end{tfae}
\end{proposition}
\begin{proof}
  (iii)$\implies$(i)$\implies$(ii) are clear. For (ii)$\implies$(iii), let $f$ map $y\le_Tx$ to the maximal $\alpha$ such that $y$ codes an end extension of $L_\alpha$. If (iii) fails, then $f$ is $\Delta_1$ in $L_{\omega_1^x}[x]$, thus bounded by collection, contradicting (ii).
\end{proof}
The end extension in (iii) is necessarily ill-founded as otherwise $\omega_1^x$ could be extracted from its code. We could also demand that the end extension satisfies a modest amount of set theory shared by the $L_\alpha$.
\begin{proposition}\label{payoffinc}
  $\msf S\subseteq\msf H_T\subseteq\msf F$.
\end{proposition}
\begin{proof}
  Let $a$ witness $b\in\msf S$. To show $b\in\msf H_T$, let $\alpha<\omega_1^b$. Since $\alpha<\omega_1^a$, a code of $L_\alpha$ is hyperarithmetic in $a$. By definition of $a$, this code is computable from $b$.\par
  Now suppose $x\in\msf H_T$. Let $\kappa<\omega_1^x$ be arbitrary and $a\in P(\kappa)\cap L_{\omega_1^x}$, say $a\in L_\alpha$ for $\alpha$ computable from $x$. Since $x\in\msf H_T$, it computes a code of $L_\alpha$ and thus a code of $(\kappa,a)$. Thus $a$ is definable over $L_\kappa[x]$.
\end{proof}
It is not clear to the author whether $\msf S=\msf H_T$ or whether $\bigcup_{x\in\msf H_T}\setb y{x\equiv_ay}=\msf F$.
\begin{proposition}\cite[Proposition 3.3]{samiforcingfree}\cite[Lemma 7.16]{mansfieldweitkampdst}
  The payoff sets $\msf S,\msf H_T,\msf F$ are $\Sigma^1_1$ and cofinal in the Turing degrees.
\end{proposition}
\begin{proof}
  For showing that $\msf S$ is $\Sigma^1_1$, we observe that $\omega_1^x\le\omega_1^y$ and $\forall x\le_ha(x\le_T b)$ are $\Sigma^1_1$. Indeed, both are of the form ``for all codes $c\in \N$, if $c$ codes a well-order, then an arithmetic condition holds''. The computations for $\msf H$ and $\msf F$ are analogous. For instance, $\kappa,\lambda<\omega_1^x$ can be coded by $x$ and a natural number, any element of $P(\kappa)\cap L_{\omega_1^x}$ can be read of $L_\lambda$ for $\lambda$ large enough, and $L_\lambda,L_{\kappa+1}[x]$ are hyperarithmetic in $\kappa,\lambda,x$.\par
  By \cref{payoffinc} it suffices to show that $\msf S$ is cofinal. Given a Turing degree $a$, $A=\setb b{\forall x\le_ha(x\le_Tb)}$ is nonempty $\Sigma^1_1(a)$ as above. Gandy's basis theorem yields $b\in A$ with $\omega_1^b\le\omega_1^a$. From $b\in A$ we deduce $b\in\msf S$ and $a\le_Tb$.
\end{proof}
Thus, determinacy of either set yields a winning strategy for player I, or equivalently a cone in this set. In particular, by \cref{payoffinc}, determinacy of $\msf S$ is the strongest and determinacy of $\msf F$ the weakest determinacy hypothesis under consideration. In fact, the proofs proceed by proving that their payoff set is included in $\msf F$ (\cite[Lemma 3.6]{samiforcingfree} and \cite[Lemma 3.3]{harringtondetsharp}) and afterwards only use a cone in $\msf F$. Sami uses the hyperarithmetic instead of the constructible hierarchy.\par
Harrington's $\theo{ZFC}$-proof also shows that $\bSigma^1_1$-completeness of $\msf H_T$ yields $0^\#$ \cite[Proof of Theorem 4.3]{harringtondetsharp}.
\subsection{Winning strategies for the Mansfield-Weitkamp game}
To deduce Harrington's principle from determinacy of $\msf F$, we will use the following result.
\begin{theorem}\label{samibaire}
  Let $\alpha,\beta$ be countable ordinals. Let $X\subseteq\alpha$ be such that for every real $y$ coding $\beta$, we have $X\in L_{\alpha+1}[y]$. Then $X\in L_{\alpha+1}$.
\end{theorem}
\begin{remark}
  This is a variant of \cite[Theorem 2.4]{samiforcingfree}, phrased in terms of the constructible instead of the hyperarithmetic hierarchy. Thus, Sami requires $\alpha$ to be computable, but obtains a slightly more fine-grained result. The fine-grained version would replace $X\in L_{\alpha+1}$ by ``$X$ is $\Sigma_n$ over $L_\alpha$''.
\end{remark}
We first prove the aforementioned quantitative strengthening of Harrington's principle assuming \cref{samibaire}.
\begin{theorem}\label{hpquant}
  Let $c$ code a winning strategy for $\msf F$ and $\alpha$ be an ordinal. Then $P(\alpha)\cap L\subseteq L_{\alpha+1}[c]$.
\end{theorem}
\begin{proof}
  By condensation, we may assume that $\alpha$ is countable. Given $X\in P(\alpha)\cap L$, let $y$ code an ordinal $\beta\ge\alpha$ such that $X\in L_\beta$. Since $c\oplus y\in\msf F$ and $\alpha\le\beta<\omega_1^{c\oplus y}$ and $X\in P(\alpha)\cap L_{\omega_1^{c\oplus y}}$, we deduce $X\in L_{\alpha+1}[c,y]$. Since this holds for all $y$ coding $\beta$, \cref{samibaire} yields $X\in L_{\alpha+1}[c]$.
\end{proof}
The converse of \cref{hpquant} is trivial: If $P(\alpha)\cap L\subseteq L_{\alpha+1}[c]$ for all $\alpha$, then $\setb x{x\ge_Tc}\subseteq\msf F$.
\begin{corollary}\cite[Proof of Lemma 3.4]{harringtondetsharp}\label{hpofdet}
  If $\msf F$ is determined, then Harrington's principle holds.
\end{corollary}
The proof of \cref{samibaire} uses a generic well-order of order type $\beta$ to eliminate $y$. There are several approaches to execute this. The forcing-free approach of \cite{samiforcingfree} relies on effective descriptive set theory and Baire category, but the computability requirement obstructs \cref{hpquant}. The other proofs construct the generic well-orders by forcing, adjoining constructible generics at an earlier stage. We follow the forcing with tagged trees of \cite{harringtondetsharp}, not the collapse forcing of \cite{mansfieldweitkampdst}, and tighten the bound.
\begin{proof}[Proof of \cref{samibaire}]
We use Steel's forcing $\Q(\beta)$ with tagged trees. Conditions are finite trees $t\subseteq\N^{<\omega}$ with maps $r\colon t\to\omega\beta\cup\set\infty$ such that $r()=\infty$ and whenever $y$ is a child of $x$, then $r(x)=\infty$ or $r(y)<r(x)$. Let $(t,r)\le(t',r')$ if $t\supseteq t'$ and $r|_{t'}=r'$. There is a restriction map $\Q(\beta)\to\Q(\gamma)$ that replaces ordinals outside $\omega\gamma$ by $\infty$.\par
If $(T,R)$ is sufficiently generic for $\Q(\beta)$, then $R(x)$ is the rank of the tree rooted at $x$. In particular, a code for $\beta$ is computable from a code for $T$, whence by assumption $X\in L_{\alpha+1}[T]$. We define a specific class forcing language to eliminate $T$.\par
A ranked sentence is built from the atomic formulas $x\in\dot T$ for $x\in\N^{<\omega}$ using possibly infinite Boolean operations. Such a sentence can be evaluated in a tree $T$. We thus obtain a forcing relation by $p\Vdash\phi$ if $T\models\phi$ for all sufficiently generic $T$ extending $p$.\par
The rank of a sentence is defined recursively by $\rk(x\in\dot T)=1,\rk(\bigwedge_i\phi_i)=\sup_i(\rk\phi_i+1),\rk(\lnot\phi)=\rk\phi+1$. The forcing relation for sentences of rank $\omega\beta+n$ is definable in $L_\beta$. (We regard $\Q(\omega\beta+n)\subseteq L_\beta$, coding for example ordinals $\omega^2\gamma+\omega m+n<\omega^2\beta$ by $(\gamma,m,n)$.) Namely,
\begin{itemize}
\item $(t,r)\Vdash x\in\dot T$ if and only if $x\in t$ or the parent $y$ of $x$ is in $t$ with $r(y)>0$.
\item $p\Vdash\bigwedge_i\phi_i$ if and only if $p\Vdash\phi_i$ for all $i$.
\item $p\Vdash\lnot\phi$ if and only if $q\Vdash\phi$ for no $q\le p$.
\end{itemize}
We show that $p\Vdash\phi$ if and only if $p|_{\rk(\phi)}\Vdash\phi$. The proof proceeds by induction, and the only nontrivial case is negation. For negation, it suffices to show that if $p|_{\rho+1}=p'|_{\rho+1}$ and $q\le p$, then there is $q'\le p'$ with $q|_\rho=q'|_\rho$. Let $q'$ have the same underlying tree and ordinals below $\omega\rho$ as $q$ and assign values in $\lointer{\omega\rho,\omega\rho+\omega}$ to the remaining new nodes.\par
We now show $X\in L_{\alpha+1}$. Let $M$ be a countable model of enough set theory in which $\alpha,\beta$ are countable; the assumption yields $X\in M$. Let $T$ be $M$-generic for $\Q(\beta)$. Since $X\in L_{\alpha+1}[T]$, it is definable over $L_\alpha[T]$. Recursively decoding such a definition, we obtain $\phi_\delta\in L_{\alpha+1}$ with $\rk(\phi_\delta)<\omega\alpha+\omega$ such that $T\models\phi_\delta$ if and only if $\delta\in X$. Let $\psi$ be the sentence $\bigwedge_{\delta\in X}\phi_\delta\land\bigwedge_{\delta\notin X}\lnot\phi_\delta$. Since $\psi\in M$ and $T\models\psi$, there is $p\in\Q(\beta)$ with $p\Vdash\psi$. Since $\rk\psi<\omega\alpha+\omega$, also $p|_{\omega\alpha+n}\Vdash\psi$ for some $n$. Thus
\[X=\setb\delta{p|_{\omega\alpha+n}\Vdash\phi_\delta}\in L_{\alpha+1}.\]
\end{proof}
\begin{remark}
  The preceding proof requires to code ordinals slightly above $\alpha$ in $L_\alpha$. While the Jensen hierarchy, whose levels of ordinal height $\omega\alpha$ have the same computable content as $L_\alpha$, often avoids such problems, this case would require an analogue reaching up to $\omega^2\alpha$. We thus used Gödel's hierarchy, staying coherent with the literature.
\end{remark}
\section{Difficulties in second-order arithmetic}\label{secmodel}
We adapt the proof of \cite[Theorem 3.1]{schindlerhpso} to show that even determinacy of $\msf F$ does not imply the existence of $0^\#$ in $\theo{ZFC}^-$. The conclusion at non-admissible levels, however, requires a more careful choice of almost disjoint subsets.\par
We first show that it suffices to prove $P(\alpha)\cap L\subseteq L_{\alpha+1}[x]$ at cardinals of $L$.
\begin{lemma}\label{detfcard}
  If $P(\kappa)\cap L\subseteq L_{\kappa+1}[x]$ whenever $\kappa$ is a cardinal in $L$, then $\msf F$ is determined.
\end{lemma}
\begin{proof}
  Let $\alpha$ be an ordinal and $\kappa=\#^L\alpha$. It suffices to show that $L_\alpha[x]$ defines a bijection $f\colon\kappa\to\alpha$, as then any constructible $X\subseteq \alpha$ can be encoded by $f^{-1}(X)\in L_{\kappa+1}[x]\subseteq L_{\alpha+1}[x]$ and definably decoded in $L_\alpha[x]$. Such a bijection can be obtained recursively from a constructible well-order of $\kappa$ of order type $\alpha$, which lies in $P(\kappa)\cap L\subseteq L_{\kappa+1}[x]$.
\end{proof}
\begin{theorem}\label{forcedetf}
  The following theories are equiconsistent:
  \begin{tfae}
  \item $\theo{ZFC}$.
  \item $Z_2$ and $\msf F$ is determined, but $0^\#$ does not exist.
  \item $\theo{ZFC}^-$ with Harrington's principle.
  \end{tfae}
\end{theorem}
\begin{proof}
  We have seen that (ii) implies (iii). Assuming (iii), the cardinals are unbounded in $L$, whence $L\models\theo{ZFC}$. We finish by constructing a model of (ii) by forcing over a model of $\theo{ZFC}$ and $V=L$ and $\forall\alpha(L_\alpha\not\models\theo{ZFC})$.\par
  Let $G$ be generic for the Lévy collapse of the ordinals to $\aleph_0$; thus $L[G]\models Z_2$. There is a class function $f$ in $L[G]$ such that $P(\kappa)\cap L=\setb{f(\kappa,n)}{n\in\N}$. Since $P(\kappa)\cap L=\setb{f(\kappa,n)}{n\in\N}$ is countable in $L[f]$, so is $\kappa$, whence $L[f]\models Z_2$.\par
  We will construct a sequence of almost disjoint subsets $c_{\kappa n\alpha}$ of $\N$ for $\kappa$ an infinite cardinal in $L$ and $\alpha<\kappa$. For this sequence, we take $x\subseteq\N$ generic for almost disjoint forcing; thus $\alpha\in f(\kappa,n)$ if and only if $x\cap c_{\kappa n\alpha}$ is finite. The sequence will be constructed such that $(c_{\kappa n\alpha})_{\kappa\le\lambda}$ is uniformly definable over $L_\lambda[f]$.\par
  We will define distinct reals $y_{\kappa n\alpha}$ and, after identifying $\N$ with $2^{<\omega}$, let $c_{\kappa n\alpha}$ be the set of prefixes of $y_{\kappa n\alpha}$. The construction of $y_{\kappa n\alpha}$ is by recursion on $\kappa$, maintaining that each $y_{\kappa n\alpha}$ codes a well-order of $\N$ of order type $\kappa$ to ensure that the reals are distinct as $\kappa$ varies. For $\kappa=\omega$ we pick countably many arithmetic reals with this property. If $\kappa=\lambda^{+L}$, then $f$ yields countability of $P(\lambda)\cap L$, thus a well-order of $\N$ of order type $\kappa$, in $L_{\lambda+1}[f]$. The resulting definable surjection $\N\to\kappa$ in $L_\kappa[f]$ enables the definition of $y_{\kappa n\alpha}$ from countably many such codes. If $\kappa$ is a limit cardinal in $L$, then, since $L_\kappa\not\models\theo{ZFC}$, a cofinal map $\lambda\to\kappa$ is definable in $L_\kappa$. Thus, a cofinal map $g\colon\omega\to\kappa$ is definable in $L_\kappa[f]$, and surjections $\N\to g(n)$ are elements of $L_{g(n)+1}[f]$, whence $L_\kappa[f]$ defines a surjection $\N\to\kappa$. As before, we can define $y_{\kappa n\alpha}$ from countably many codes of well-orders of $\N$ of order type $\kappa$.\par
  Then $L[x]\models\theo{ZFC}^-$. We show that $\msf F$ is determined in $L[x]$ using \cref{detfcard}. If $\kappa$ is a cardinal in $L$, then the uniform definition of the $c_{\kappa n\alpha}$ enables to recover $f(\kappa,-)$ definably in $L_\kappa[x]$, whence $P(\kappa)\cap L\subseteq L_{\kappa+1}[x]$ by definition of $f$. Similarly, $L[x]\models V=H_{\omega_1}$. Since we started from a model without an inaccessible cardinal, $L$ still has no inaccessible cardinal in $L[x]$, whence $0^\#$ does not exist.
\end{proof}
\begin{remark}
  The analogue of \cite[Theorem 3.2]{schindlerhpso} can be obtained similarly: From a model of $\theo{ZFC}$ with a remarkable cardinal, we obtain a model of $Z_3$ in which $\msf F$ is determined. Combining their proof with \cref{forcedetf} is routine and can be executed by current LLMs.
\end{remark}
\printbibliography

@BOOK{chenghpbook,
  AUTHOR = {Cheng, Yong},
  PUBLISHER = {Springer, Singapore},
  URL = {https://doi.org/10.1007/978-981-13-9949-7},
  DATE = {2019},
  DOI = {10.1007/978-981-13-9949-7},
  ISBN = {978-981-13-9948-0; 978-981-13-9949-7},
  NOTE = {An example based on Harrington's principle},
  PAGES = {xiv+122},
  SERIES = {SpringerBriefs in Mathematics},
  TITLE = {Incompleteness for higher-order arithmetic},
}

@ARTICLE{schindlerhpso,
  AUTHOR = {Cheng, Yong and Schindler, Ralf},
  URL = {https://doi.org/10.1017/jsl.2014.31},
  DATE = {2015},
  DOI = {10.1017/jsl.2014.31},
  ISSN = {0022-4812,1943-5886},
  JOURNALTITLE = {J. Symb. Log.},
  NUMBER = {2},
  PAGES = {477--489},
  TITLE = {Harrington's principle in higher order arithmetic},
  VOLUME = {80},
}

@BOOK{doddbook,
  AUTHOR = {Dodd, A. J.},
  PUBLISHER = {Cambridge University Press, Cambridge-New York},
  DATE = {1982},
  ISBN = {0-521-28530-5},
  PAGES = {xxxviii+229},
  SERIES = {London Mathematical Society Lecture Note Series},
  TITLE = {The core model},
  VOLUME = {61},
}

@ARTICLE{duboseitersharp,
  AUTHOR = {DuBose, Derrick Albert},
  URL = {https://doi.org/10.2307/2274643},
  DATE = {1990},
  DOI = {10.2307/2274643},
  ISSN = {0022-4812,1943-5886},
  JOURNALTITLE = {J. Symbolic Logic},
  NUMBER = {2},
  PAGES = {502--525},
  TITLE = {The equivalence of determinacy and iterated sharps},
  VOLUME = {55},
}

@ARTICLE{harringtondetsharp,
  AUTHOR = {Harrington, Leo},
  URL = {https://doi.org/10.2307/2273508},
  DATE = {1978},
  DOI = {10.2307/2273508},
  ISSN = {0022-4812,1943-5886},
  JOURNALTITLE = {J. Symbolic Logic},
  NUMBER = {4},
  PAGES = {685--693},
  TITLE = {Analytic determinacy and {$0\sp{\sharp }$}},
  VOLUME = {43},
}

@BOOK{jechbook,
  AUTHOR = {Jech, Thomas},
  PUBLISHER = {Springer-Verlag, Berlin},
  DATE = {2003},
  EDITION = {millennium},
  ISBN = {3-540-44085-2},
  PAGES = {xiv+769},
  SERIES = {Springer Monographs in Mathematics},
  TITLE = {Set theory},
}

@BOOK{kanamoribook,
  AUTHOR = {Kanamori, Akihiro},
  PUBLISHER = {Springer-Verlag, Berlin},
  DATE = {1994},
  ISBN = {3-540-57071-3},
  NOTE = {Large cardinals in set theory from their beginnings},
  PAGES = {xxiv+536},
  SERIES = {Perspectives in Mathematical Logic},
  TITLE = {The higher infinite},
}

@ARTICLE{z2compzfc,
  AUTHOR = {Kanovei, Vladimir and Lyubetsky, Vassily},
  URL = {https://www.mdpi.com/2075-1680/14/12/865},
  DATE = {2025},
  DOI = {10.3390/axioms14120865},
  ISSN = {2075-1680},
  JOURNALTITLE = {Axioms},
  NUMBER = {12},
  TITLE = {Notes on the Equiconsistency of ZFC Without the Power Set Axiom and Second-Order Arithmetic},
  VOLUME = {14},
}

@BOOK{kechrisdst,
  AUTHOR = {Kechris, Alexander S.},
  PUBLISHER = {Springer-Verlag, New York},
  URL = {https://doi.org/10.1007/978-1-4612-4190-4},
  DATE = {1995},
  DOI = {10.1007/978-1-4612-4190-4},
  ISBN = {0-387-94374-9},
  PAGES = {xviii+402},
  SERIES = {Graduate Texts in Mathematics},
  TITLE = {Classical descriptive set theory},
  VOLUME = {156},
}

@BOOK{mansfieldweitkampdst,
  AUTHOR = {Mansfield, Richard and Weitkamp, Galen},
  PUBLISHER = {The Clarendon Press, Oxford University Press, New York},
  DATE = {1985},
  ISBN = {0-19-503602-6},
  NOTE = {With a chapter by Stephen Simpson},
  PAGES = {vii+144},
  SERIES = {Oxford Logic Guides},
  TITLE = {Recursive aspects of descriptive set theory},
  VOLUME = {11},
}

@INCOLLECTION{countablethis,
  AUTHOR = {Martin, Donald A.},
  PUBLISHER = {Springer, Berlin},
  URL = {https://doi.org/10.1007/BFb0071698},
  BOOKTITLE = {Cabal seminar 79--81},
  DATE = {1983},
  DOI = {10.1007/BFb0071698},
  ISBN = {3-540-12688-0},
  PAGES = {97--106},
  SERIES = {Lecture Notes in Math.},
  TITLE = {The largest countable this, that, and the other},
  VOLUME = {1019},
}

@BOOK{martindetbook,
  AUTHOR = {Martin, Donald A.},
  URL = {https://www.math.ucla.edu/~dam/booketc/D.A._Martin,_Determinacy_of_Infinitely_Long_Games.pdf},
  DATE = {2018},
  EDITION = {Draft September 2018},
  TITLE = {Determinacy of {I}nfinitely {L}ong {G}ames},
}

@ARTICLE{samiforcingfree,
  AUTHOR = {Sami, Ramez L.},
  URL = {https://doi.org/10.4064/fm-160-2-153-159},
  DATE = {1999},
  DOI = {10.4064/fm-160-2-153-159},
  ISSN = {0016-2736,1730-6329},
  JOURNALTITLE = {Fund. Math.},
  NUMBER = {2},
  PAGES = {153--159},
  TITLE = {Analytic determinacy and {$0^{\sharp}$}. {A} forcing-free proof of {H}arrington's theorem},
  VOLUME = {160},
}

@BOOK{schindlerbook,
  AUTHOR = {Schindler, Ralf},
  PUBLISHER = {Springer, Cham},
  URL = {https://doi.org/10.1007/978-3-319-06725-4},
  DATE = {2014},
  DOI = {10.1007/978-3-319-06725-4},
  ISBN = {978-3-319-06724-7; 978-3-319-06725-4},
  NOTE = {Exploring independence and truth},
  PAGES = {x+332},
  SERIES = {Universitext},
  TITLE = {Set theory},
}
\end{document}